\documentclass[12pt]{article}
\usepackage{fullpage}
\usepackage[utf8]{inputenc}
\usepackage{amsmath,amsfonts,amssymb,latexsym,multicol,graphicx,float,mdframed}
\usepackage{amsthm}
\usepackage{tikz}
  \usetikzlibrary{decorations.pathmorphing}
  \usetikzlibrary{automata,positioning,calc}
\usepackage{stmaryrd}

\usepackage{comment}

\newtheorem{thm}{Theorem}
\newtheorem*{mthm}{Theorem 3}
\newtheorem{lem}[thm]{Lemma}

\newtheorem{rem}[thm]{Remark}
\newtheorem{defi}[thm]{Definition}

\newcommand{\N}{\mathbb N}
\newcommand{\Z}{\mathbb Z}

\newcommand{\lefto}{\leftarrowtriangle}
\newcommand{\righto}{\rightarrowtriangle}

\newmdenv[linecolor=black]{sol}

\bibstyle{plain}

\title{Time-symmetry is undecidable for one-dimensional cellular automata}
\author{Anah\'i Gajardo$^a$ \and Ville Salo$^b$}
\date{$^a$Departamento de Ingeniería Matemática,\\ Universidad de Concepción, Chile\\
$^b$Department of Mathematics and Statistics,\\ University of Turku, Finland}
\begin{document}
\maketitle
\begin{abstract}
Time-symmetry is the property of a (reversible) dynamical system of being conjugate to its own inverse through an involution, which implies that behaviours observed when going forward are indistinguishable from those going backward. In the case of cellular automata, we usually require this conjugating involution to itself be a cellular automaton. If the involution is known, time-symmetry can be verified by just simulating the composition on every local configuration. However, finding the involution may be very difficult. Indeed, its undecidability has been established in dimension $d\ge 2$. In the present work, we prove the undecidability of time-symmetry of one-dimensional cellular automata.
In order to achieve this, we adapt techniques already used to prove the undecidability of conjugacy of one-dimensional cellular automata, concluding that time-symmetry is recursively inseparable from the property of the cellular automaton not being topologically conjugate to one's inverse.
\end{abstract}


\section{Introduction}

Time-symmetry is a physical notion that describes a strong form of reversibility.
In time-symmetric systems, not only an inverse function exists, but the inverse is conjugated to the direct function.
Moreover, the conjugation is an involution, which makes the arrow of time completely unidentifiable.
Particle systems in physics have this symmetry: in order to reverse the time it is enough to reverse the velocity of each particle.
In~\cite{GKM12}, time-symmetry is introduced in the context of cellular automata (CA). The definition is as follows.

\begin{defi}
\label{def:TimeSymmetry}
We say a reversible $d$-dimensional cellular automata $F:A^{\Z^d}\to A^{\Z^d}$ is
\item\emph{time-symmetric} if there exists a cellular automaton $H:A^{\Z^d}\to A^{\Z^d}$ which is an involution, $H^2 = \mathrm{id}$, and which makes $F$ conjugated to its own inverse: 
\begin{equation}\label{eq:TS}
 F^{-1}= H\circ F\circ H.
\end{equation}
\end{defi}

From the definition, it is not difficult to see that $F\circ H$ is also an involution. Thus, time symmetric CA can be also characterised as those which are a composition of two involutions.
This notion has been also explored in a pure algebraic framework, where $F$ and $H$ are elements of a given group and $\circ$ is the group operation; in that case elements satisfying equation (\ref{eq:TS}) are called \emph{strong real}~\cite{Gow81}.

Relevant examples described in~\cite{GKM12} are: Langton's Ant~\cite{Lang86}, and the Margolus particle system~\cite{Marg}; but there are others as the Ising model~\cite{MargToff}, and the SMART Turing machine~\cite{COT17}. (Although some of these are more naturally considered as Turing machines than cellular automata.)

Among the more relevant results about time-symmetry of CA, we should mention the following:
\begin{itemize}
\item Any reversible cellular automata can be simulated by a time symmetric CA \cite{GKM12}.
\item For $d\ge 2$, it is undecidable to know whether a given reversible CA is time symmetric or not.
\end{itemize}


It is not necessary to make precise what specific formal notion of simulation is referred to in the first item, as the construction is so simple: $F$ is a reversible CA, then $F\times F^{-1}$ is always time symmetric and the reader can readily understand in what senses it simulates $F$.
The second property is proven by reduction from the domino problem (equivalently, the Wang tiling problem in dimension two) by using techniques which are similar to those used to prove the undecidability of reversibility of 2-dimensional CA in~\cite{Kari94}.
These techniques are not applicable to one dimensional CA, and the decidability of time-symmetry in dimension 1 was left open in \cite{GKM12}.

In one dimensional systems, undecidability results are usually established by reduction from undecidable problems about Turing machine dynamics, as in~\cite{KariOllinger}.
However, embeddings between Turing machines into cellular automata sometimes introduce time-symmetry by construction. In particular, both the Turing machines given in~\cite{KariOllinger} and their associated cellular automata are all time symmetric.

On the other hand, conjugacy of CA has been studied previously in several references. Epperlein studied several aspects of it in \cite{Ep17}, and raised the question of its decidability in general. The problem was shown undecidable in \cite{JaKa20} by Jalonen and Kari. More relevant to our paper, the second-named author showed in \cite{Salo22} that conjugacy is undecidable for reversible cellular automata, even if we require the conjugation to be an involution (furthermore, the undecidability is proved in a finitely-generated group of cellular automata).

The proof in~\cite{Salo22} is performed by reduction from the periodicity problem of Turing machines, which was proved undecidable in~\cite{KariOllinger}. This proof needs the definition of two CA that simulate a Turing machine in two particular ways. We do not see a way to rule out sporadic time-symmetries in these cellular automata, so it does not resolve time-symmetry. Nevertheless, the ideas exposed in that paper are key to the present one, and two slight modifications to that model allow to establish the undecidability of time-symmetry, even if we relax the restriction on the conjugation function to be an involution, or even to be a CA.

We also consider some variants of time-symmetry. Definition~\ref{def:TimeSymmetry} asks the involution $H$ to be a CA. But this choice leaves out paradigmatic systems that one would like to consider time symmetric, as the \emph{right shift}, which is conjugated to its inverse (the \emph{left shift}) through the whole reflection of the tape, which is a non local involution. For this reason, in \cite{GKM12} a variant of time-symmetry is suggested, which we call here \emph{abstract time-symmetry}. In~\cite{GKM12}, it is also suggested to open the definition to admit a conjugation $H$ which may be not an involution. We call this property \emph{weak time-symmetry}. Finally, we also consider the concept of \emph{weak abstract time-symmetry} to denote CA which are conjugated to their inverses through an arbitrary continuous function. 

It is easy to see that time-symmetry implies weak time symmetry and abstract time symmetry.
Also, weak time-symmetry and abstract time-symmetry each imply weak abstract time symmetry.
In this paper we prove that these four definitions of time-symmetry are undecidable.
More precisely, we consider the next four problems.

\begin{description}
\item [(Time-Symmetry)] Given a 1-dimensional cellular automata $F$, decide whether $F$ is time symmetric.
\item [(Abstract-Time-Symmetry)] Given a 1-dimensional cellular automata $F$, decide whether $F$ is abstractly time symmetric.
\item [(Weak-Time-Symmetry)] Given a 1-dimensional cellular automata $F$, decide whether $F$ is weakly time symmetric.
\item [(Weak-Abstract-Time-Symmetry)] Given a 1-dimensional cellular automata $F$, decide whether $F$ is weakly abstract time symmetric.
\end{description}

In order to state our main result in a more proper way, we introduce the next definition.

\begin{defi}
Given $n$ sets $P_1,\dots, P_n$ of natural numbers, we say that they are \emph{jointly undecidable}
if their intersection and the intersection of their complements are recursively inseparable: $\cap_{i=1}^n P_i$ and $\cap_{i=1}^n P_i^c=\left(\cup_{i=1}^n P_i\right)^c$ are recursively inseparable.
\end{defi}

Proving a joint undecidability statement is of course performed by a computable reduction from an undecidable problem, which for positive instances produces an element of the intersection, and for negative instances produces an element not in any of the sets $P_i$. When $P_1$, ..., $P_n$ are jointly undecidable, they are, in particular, all undecidable individually. Moreover, for every $i\in\{1,\dots,n\}$, $P_i$ and $\left(\cup_{j=1}^n P_j\right)^c$ are recursively inseparable. 


In our case, (Time-Symmetry) is a subset of the other three problems, while (Weak-Abstract-Time-Symmetry) contains the other three problems. Our main theorem can be stated as follows.

\begin{thm}
\label{thm:Intro}
Problems (Time-Symmetry), (Abstract-Time-Symmetry), (Weak-Time-Symmetry) and (Weak-Abstract-Time-Symmetry) and (Periodicity) are jointly undecidable. In particular, all four variants of time-symmetry are algorithmically undecidable.
\end{thm}

Here, (\textbf{Periodicity}) refers to the problem of periodicity of a given cellular automaton. This is well-known to be undecidable \cite{KariOllinger}, but strengthens the joint undecidability statement.


We develop the proof of this theorem through Section~\ref{sec:counters} and~\ref{sec:conjugacy} and collection the proof in Section~\ref{sec:Proof}.
In Section~\ref{sec:endings} we include some related questions and discussion.
The next section provides the basic definitions and background results.

\section{Definitions and basic facts}\label{sec:defs}

Given natural number $P\ge 2$, 
$\Z_{P}=\Z/P\Z$ is the cyclic group of order $P$, with the modular addition $\oplus_P$.
Natural numbers include 0 in this article.

Given a finite set $A$, a one-dimensional configuration $x$ in $A$ is a bi-infinite sequence $(x_i)_{i\in\Z}$ of symbols in $A$, and the set of one-dimensional configurations in $A$ is denoted by $A^\Z$.
Given a configuration $x\in A^\Z$, and a set $N\subset\Z$, $x|_N$ denotes the restriction of $x$ to $N$. 
The shift function $\sigma:A^\Z\to A^\Z$ is defined as $\sigma(x)_i=x_{i+1}$, for all $i\in\Z$.


The definition of one-dimensional cellular automata is given as follows.

\begin{defi}
  A \emph{one-dimensional cellular automaton} \!(CA) over the alphabet $A$ is a function $F:A^{\Z}\to A^{\Z}$ where $A$ is a finite set called the \emph{state set}, and for which there exists a \emph{radius} $r\in\N$ and a \emph{local function} $f:A^{[-r,r]} \to A$, such that
\[ \forall x \in A^\Z, i \in \Z: F(x)_i=f\left(\sigma^i(x)|_{[-r,r]}\right).\]
If $r=0$, $F$ is called \emph{autarkic}.
\end{defi}

The set of cellular automata can be also characterised as those continuous functions from $A^{\Z}$ to $A^{\Z}$ which commute with the shift $\sigma$, that is: automorphisms of $(A^\Z,\sigma)$. 
Here, $A$ is provided with the discrete topology and $A^{\Z}$ with the corresponding product topology.
With this, $A^\Z$ becomes compact and, thus, continuous bijective functions have continuous inverses, which means that the inverse of a CA is also a CA.

A \emph{conjugation} between two functions $F$ and $G$ is a bijective and continuous function $\phi$ such that $F=\phi^{-1}\circ G\circ \phi$. If such $\phi$ exists, we say that $F$ and $G$ are \emph{conjugated}.

We consider three different relaxations of time-symmetry.

\begin{defi}
We say a reversible $d$-dimensional cellular automaton $F:A^{\Z^d} \to A^{\Z^d}$ is

\begin{itemize}
\item \emph{abstractly time symmetric} if it is conjugated to $F^{-1}$ through a continuous involution; 
\item \emph{weakly time symmetric} if it is conjugated to $F^{-1}$ through a cellular automaton; and
\item \emph{weakly time symmetric} if it is conjugated to $F^{-1}$ through a continuous function.
\end{itemize}
\end{defi}

Finally, basic objects in this study are Turing machines, but here they are seen as dynamical systems; thus, we do not define any initial or halting state, nor a blank symbol. 
We consider only complete and reversible machines, that run forever both forward and backward.

\begin{defi}\label{defi:TM} 
A Turing machine (TM) is determined by the given of three elements $M=(Q,\Sigma,\delta)$, where $Q$ is a finite set of \emph{states}, $\Sigma$ is an \emph{alphabet}, 
and $\delta$ is the \emph{local transition function}.
A \emph{configuration} is a tuple $(q,i,w)\in X=Q\times\mathbb{Z}\times \Sigma^\mathbb{Z}$, where $q$ is the \emph{current state}, $i$ is the \emph{head position}, and $w$ represents the contents of a \emph{bi-infinite tape} which contains one symbol of $\Sigma$ in each cell. 
For the local transition function we adopt the 4-tuple formalism where $Q=Q_w\sqcup Q_m$ and $\delta$ is given by two functions: $\delta_w:Q_w\times \Sigma \to Q\times\Sigma$ and $\delta_m:Q_m\to\{-1,1\}\times Q$.
These functions specify, for each state $q\in Q$, whether the head will read/write or move, and determine which will be the next state, the next symbol under the head, if $q\in Q_w$, and the next position of the head, if $q\in Q_m$.
In this way, the \emph{global transition function} $T:X\to X$ is computed for each configuration $(q,i,w)$ as follows:
\begin{itemize}
\item If $q\in Q_w$, and $\delta_w(q,w_i)=(\tilde{q},s)$, then $T(q,i,w)=(\tilde{q},i,\tilde{w})$, where
\[
\tilde{w}_j=\left\{
\begin{array}{ll} 
w_j&\textrm{if } j\not=i,\\
s&\textrm{if } j=i.
\end{array}\right.
\]
\item If $q\in Q_m$,  and $\delta_m(q)=(k,\tilde{q})$, then $T(q,i,w)=(\tilde{q},i+k,w)$.
\end{itemize}
\end{defi}

With this definition, the inverse of a bijective Turing machine is also a Turing machine, that is, bijective machines are properly reversible.
Reversibility of Turing machines specified in this fashion is a direct combinatorial task, and the local transition function of the inverse can be directly extracted from $\delta$.
The moving and writing state sets, $\tilde{Q}_m$ and $\tilde{Q}_w$ respectively, will be different in the reverse machine, but if we call $\tilde{\delta}_w$ and $\tilde{\delta}_w$ the local transition functions of the reverse machine,  we will have the following:

\begin{itemize}
\item $q\in Q_w$ and $\delta_w(q,s)=(\tilde{q},\tilde{s})$ if and only if $\tilde{q}\in \tilde{Q}_w$ and $\tilde{\delta}_w(\tilde{q},\tilde{s})=(q,s)$, and
\item $q\in Q_m$ and $\delta_m(q)=(k,\tilde{q})$ if and only if $\tilde{q}\in \tilde{Q}_m$ and $\tilde{\delta}_m(\tilde{q})=(-k,q)$.
\end{itemize}

\section{Working tapes and asymmetrical counting}\label{sec:counters}

One of the difficulties of representing a Turing machine as a cellular automaton is the head: while a Turing machine has only one head, cellular automata will necessarily allow the presence of an infinite amount of heads, whenever the heads are represented by any type of local configuration.
These ``heads'' may interact, and this will distort the dynamics of the system.
In what follows, we assume that $M=(Q,\Sigma,\delta)$ is a reversible Turing machine as described in Definition~\ref{defi:TM}.

We will thus limit the \emph{working segment} of each head so that working segments of distinct heads are always disjoint.
There are a few ways to achieve this, and the most classical one is the trick of using arrows that point toward the head.
In this model, heads are represented by cells containing a symbol in $Q$, and the tape content is represented by symbols in $\Sigma\times\{\righto,\lefto\}$.
The working segment of a head at position $i$ is defined as the set of cells to the left of $i$ that have a state in $\Sigma\times\{\righto\}$, together with $i$ and the set of cells to the right of $i$ that have a state in $\Sigma\times\{\lefto\}$.

More precisely, if define $\pi : Q \cup \Sigma\times\{\righto,\lefto\} \to Q \cup \{\righto,\lefto\}$ by $\pi|_Q = \mathrm{id}_Q$ and $\pi((s,d)) = d$ on $\Sigma\times\{\righto,\lefto\}$, then, in any configuration $x \in (Q \cup \Sigma\times\{\righto,\lefto\})^\Z$, the maximal intervals $I \subseteq \Z$ (possibly infinite in one or two directions) such that $\pi(x|_I)$ is of the form $\righto^m q \lefto^n$ (i.e.\ the working segments) are disjoint from each other.
In turn, the part of the tape which does not belong to a working segment partitions into maximal \emph{degenerate segments}, whose $\pi$-image is of the form $\righto^m  \lefto^n$ ($m, n \in \N$) and the head is missing.
These degenerate segments are static, and we define the CA rule to ensure that the working segments never change (although the position of the head and the symbols inside them do).

While the head does not attempt to move or write outside its working segment, the machine will write and move as usual, flipping the arrows in such a way that its working segment remains unchanged.
Otherwise, a different behaviour is defined, depending on what we want to preserve.
The necessary CA rules to obtain this behaviour are the following, the symbol ``$*$'' meaning that whatever appears at its place, the result will be the same.

\begin{sol}
If $\delta_w(q,s)=(\tilde{q},\tilde{s})$, then 
$f\left(*,q,{s\choose \lefto}\right)=\tilde{q}$ and 
$f\left(q,{s\choose \lefto}, *\right)={\tilde{s}\choose \lefto}$.\\
If $\delta_m(q)=(1,\tilde{q})$, then 
$f\left(*,q,{a\choose \lefto}\right)={a\choose \righto}$ and 
$f\left(q,{a\choose \lefto}, *\right)=\tilde{q}$, for every $a\in\Sigma$.\\
If $\delta_m(q)=(-1,\tilde{q})$, then 
$f\left({a\choose \righto},q,*\right)={a\choose \lefto}$ and 
$f\left(*,{a\choose \righto},q\right)=\tilde{q}$, for every $a\in\Sigma$.
\end{sol}

We will need our CA to be reversible. To ensure that reversibility is not broken near the boundary, we introduce an arrow of time on each head, and make the machine flip this arrow each time the boundaries of the working segment are visible by the head; specifically, replacing the set of states $Q$ of the original Turing machine by $Q \times \{+, -\}$.
We apply $\delta$ when the head is in one of the states in $Q \times \{+\}$, and $\tilde{\delta}$ otherwise.
This translates in the next rules.

\begin{sol}
If $\delta_w(q,s)=(\tilde{q},\tilde{s})$, then\\ 
$f\left(*,{+\choose q},{s\choose \lefto}\right)={+\choose \tilde{q}}$, \qquad
$f\left({+\choose q},{s\choose \lefto}, *\right)={\tilde{s}\choose \lefto}$,\\
$f\left(*,{-\choose \tilde q},{\tilde s\choose \lefto}\right)={-\choose q}$, \qquad
$f\left({-\choose \tilde q},{\tilde s\choose \lefto}, *\right)={s\choose \lefto}$.\\
If $\delta_m(q)=(1,\tilde{q})$, then \\
$f\left(*,{+\choose q},{a\choose \lefto}\right)={a\choose \righto}$, \qquad
$f\left({+\choose q},{a\choose \lefto}, *\right)={+\choose \tilde{q}}$,\\
$f\left({a\choose \righto},{-\choose \tilde q},*\right)={a\choose \lefto}$, \qquad
$f\left(*,{a\choose \righto},{-\choose \tilde q}\right)={-\choose q}$, for every $a\in\Sigma$.\\
If $\delta_m(q)=(-1,\tilde{q})$, then \\
$f\left({a\choose \righto},{+\choose q},*\right)={a\choose \lefto}$,  \qquad
$f\left(*,{a\choose \righto},{+\choose q}\right)={+\choose \tilde{q}}$,\\
$f\left(*,{-\choose \tilde q},{a\choose \lefto}\right)={a\choose \righto}$, \qquad
$f\left({-\choose \tilde q},{a\choose \lefto}, *\right)={-\choose q}$, for every $a\in\Sigma$.
\end{sol}

The practical effect of this is that if the machine is about to bump or write in the border, the arrow of time is reversed, and it begins to retrace its steps backward.
A boundary may be identified as an arrow pointing in the opposite direction or as a cell with a head (or other symbol that we will specify later).
In the next box, $\#$ represents any symbol expressing that the cell is outside the working segment of the head.

\begin{sol}
If $q\in Q_w$, then $f\left(*,{+\choose q},\#\right)={-\choose q}$.\\
If $q\in \tilde{Q}_w$, then $f\left(*,{-\choose q},\#\right)={+\choose q}$.\\
If $\delta_m(q)=(1,\tilde{q})$, then 
$f\left(*,{+\choose q},\#\right)={-\choose q}$, and $f\left(\#,{-\choose \tilde q},*\right)={+\choose \tilde q}$.\\
If $\delta_m(q)=(-1,\tilde{q})$, then 
$f\left(\#,{+\choose q},*\right)={-\choose q}$, and $f\left(*,{-\choose \tilde q},\#\right)={+\choose \tilde q}$.
\end{sol}


Of course, by construction this defines a CA that is time symmetric. It suffices to flip the time arrow to reverse the time.
Here we want the cellular automata to avoid time-symmetry, in general.
The trick we adopt to achieve this is to add counters to the cellular automaton, both to the symbol that represents the head, and into a set of special symbols that we call \emph{boundary counters}.
The counter over the head is always increasing modulo $P$, independently on the sign and the boundaries. We will not describe this rule in a specific way, because it is too simple.

The trick of counters on the boundaries is adapted from \cite{Salo22}, where a single counter was enabled and disabled by a nearby machine head, where as here we need multiple counters between which we can toggle.
Concretely, we add a new possible state to the cells, called \emph{boundary counter}.
This state is a $k+1$-tuple: $(j,c_0,c_1,\dots,c_{k-1})\in\Z_k\times\Z_{p_0}\times\Z_{p_1}\times\dots\times\Z_{p_{k-1}}$, where $p_0$, $p_1,\dots p_{k-1}$ are $k$ different prime numbers.
The first coordinate indicates which clock is active, and only the corresponding clock is incremented; in the presence of a head at the right, trying to move on the boundary counter, the active clock stops and the indicator is incremented one unit. 
More precisely, if $x$ is the content of the cell at its right side, two cases appear.
\begin{itemize}
\item If $x=(i,+,q)$ and $\delta(q)=(-1,\tilde q)$, or $x=(i,-,q)$ and $\tilde{\delta}(q)=(-1,\tilde q)$, then:
\[ f(*,(j,c_0,c_1,\dots,c_j,\dots,c_{k-1}),x)=(j\oplus_k 1,c_0,c_1,\dots,c_j,\dots,c_{k-1}).\]
\item If $x$ is in any other case, then:
\[ f(*,(j,c_0,c_1,\dots,c_j,\dots,c_{k-1}),x)=(j,c_0,c_1,\dots,c_j\oplus_{p_j} 1,\dots,c_{k-1}).\]
\end{itemize}

In summary, given $k\ge 3$, $P\in \N$, and $\{p_j\}_{j\in\Z_k}$, $k$ different prime numbers, for a Turing machine $M=(Q,\Sigma,\delta)$, we define a radius 1 cellular automaton $F_M$, with alphabet
\[
A\ =\ (\Sigma \times \{\lefto,\righto\})\ \cup\
(\Z_P \times \{+, -\}\times Q)\ \cup\
(\Z_k\times \Z_{p_0} \times \cdots \times\Z_{p_{k-1}}),
\]
whose local rule $f_M$ was described above.
Figure \ref{fig:tape} shows an example of a possible configuration of this model.
When the machine $M$ is reversible, the CA $F_M$ is also reversible, and its inverse has also radius 1.

\begin{center}
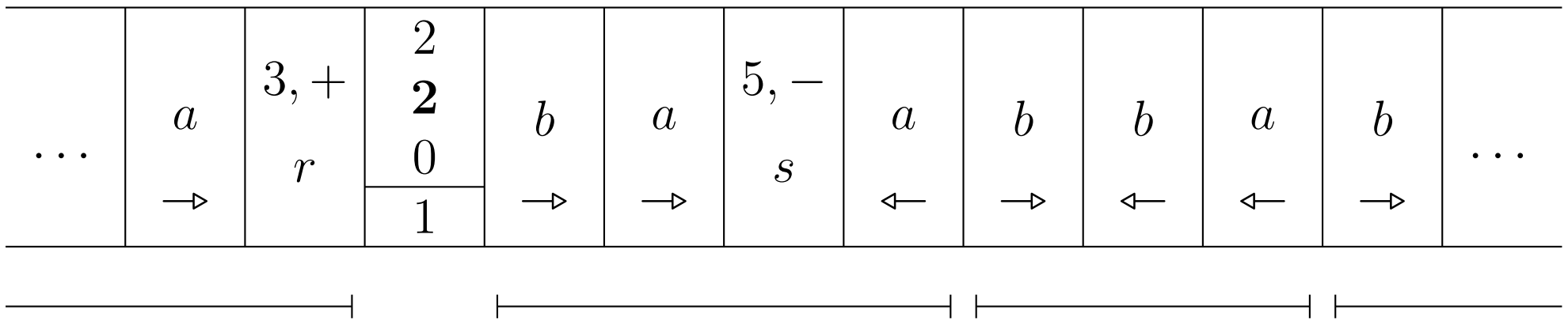
\begin{figure}[!htb]
\begin{tikzpicture}
\draw (-6,0)--(7,0);
\draw (-6,2)--(7,2);
\foreach \i in {-5,-4,...,6}
{
    \draw (\i,0)--(\i,2);
}
\node at (-4.5,0.375) {$\righto$};
\node at (-3.5,0.633) {$r$};
\node at (-1.5,0.375) {$\righto$};
\node at (-0.5,0.375) {$\righto$};
\node at (0.5,0.633) {$s$};
\node at (1.5,0.375) {$\lefto$};
\node at (2.5,0.375) {$\righto$};
\node at (3.5,0.375) {$\lefto$};
\node at (4.5,0.375) {$\lefto$};
\node at (5.5,0.375) {$\righto$};
\node at (-4.5,1.075) {$a$};
\node at (-3.5,1.366) {$3,+$};
\node at (-1.5,1.075) {$b$};
\node at (-0.5,1.075) {$a$};
\node at (0.5,1.366) {$5,-$};
\node at (1.5,1.075) {$a$};
\node at (2.5,1.075) {$b$};
\node at (3.5,1.075) {$b$};
\node at (4.5,1.075) {$a$};
\node at (5.5,1.075) {$b$};
\node at (-2.5,0.25) {1};
\draw (-3, 0.5)--(-2, 0.5);
\node at (-2.5,0.75) {0};
\node at (-2.5,1.25) {\bf 2};
\node at (-2.5,1.75) {2};
\node at (-5.5,0.75) {$\cdots$};
\node at (6.5,0.75) {$\cdots$};
\draw[-|] (-6,-.5)--(-3.1,-.5);
\draw[|-|] (-1.9,-.5)--(1.9,-.5);
\draw[|-|] (2.1,-.5)--(4.9,-.5);
\draw[|-] (5.1,-.5)--(7,-.5);
\end{tikzpicture}
\caption{Example of a configuration of the CA associated to a given Turing machine.
We see two heads: one at state $r$ computing forward in time with a counter in state 3, and the other at state $s$ computing backward with a counter in state 5.
As indicated in the figure, the tape segment of the first head is unlimited by the left and limited by a boundary counter by the right.
The second head is limited by the same wall clock by the left and by two opposite arrows on the right side.
There is also a ``degenerate segment'' of length three, and an unlimited segment at the right.
The boundary counter has tree clocks, $k=3$, and only its second clock (of index 1) is active.}\label{fig:tape}
\end{figure}
\end{center}

The introduction of all of these counters has the effect of destroying the time-symmetry, as we will prove in the next section.
The role of the clock over the heads is to ensure that, in presence of heads, the period of the configuration cannot be smaller than $P$ (indeed, it will be a multiple of $P$). That is why we need to take $P={\displaystyle \prod_{j=0}^{k-1}p_j}$.

\begin{rem}
An alternative to using an arrow of time and bounded working tapes is the conveyor belt method, where instead of flipping an arrow of time, we simply route two tapes (one of which is spatially inverted) into a conveyor belt at the ends of the working segment. Both methods have their own notational difficulties, and either mechanism works equally well in conjunction with counters.
\end{rem}


\section{Conjugacy}\label{sec:conjugacy}

Now we recall and adapt some tools from~\cite{Salo22}.

\begin{defi}
Given a dynamical topological system $(X,F)$, and two naturals $p$ and $q$, we say that $F$ has property $p\rightsquigarrow q$ if:
\begin{itemize}
\item there is a point $x$ of period $p$, a point $y$ of period $q$; and
\item there exists a point $z$ such that:
\[ x\in \overline{\{F^n(z)\}_{n\le 0}} \quad\wedge\quad y\in \overline{\{F^n(z)\}_{n\ge 0}}\]
\end{itemize}
\end{defi}

The next lemma is direct (just invert the orbit).

\begin{lem}
If $F$ has the property $p\rightsquigarrow q$, then $F^{-1}$ has the property $q\rightsquigarrow p$.
\end{lem}

It is easy to see that $p\rightsquigarrow q$ is a topological invariant, which immediately gives the next lemma.

\begin{lem}
\label{lem:NotTimeSymmetric}
If $F$ has the property $p\rightsquigarrow q$ but not the property $q\rightsquigarrow p$, then $F$ is not conjugate to $F^{-1}$.
\end{lem}

Lemma~\ref{lem:PeriodicTS} is analogous to Lemma 7 in~\cite{Salo22}. It can also be seen as an extension of Proposition 3 in~\cite{GKM12}, which establishes time-symmetry of autarkic CA. This is because Turing machine heads in the present simulation do not interact between them, acting in an autarkic way. Thus, when they are periodic, all the arguments of~\cite{GKM12} work.

\begin{lem}
\label{lem:PeriodicTS}
If $M$ is periodic, then the cellular automaton $F_M$ is periodic and time symmetric.
\end{lem}

\begin{proof}
First, let us ignore the counters, and think about the Turing machine $M$ only.
We first claim that if $M$ is periodic of period say $n$, the CA $F_M$ is also periodic.
For this, it suffices to show that the movement of each head is bounded, as then (since the heads do not interact), by the pigeonhole principle, the area of the global tape that is affected by the head eventually repeats its state.

From the periodicity of $M$, it is clear that if a head never finds a boundary, its behaviour will be periodic, since it perfectly simulates the behaviour of $M$.
On the other hand, if a head do find a boundary cell, its time direction is fliped, and it start moving backward.
If it finds another, or the same, boundary cell, its time direction will be flipped again and the whole story will repeat, producing a periodic behaviour.
We remark that periodicity of $M$ imply that, if the head does not find another boundary, it will any way comeback to the same cell before $N$ steps, thus in any case its movement will be periodic.

Thus if $M$ is periodic, each of the heads of $F_M$ will have a periodic behaviour with period bounded by $n$.
Due to the different counters, in the worst case, the length of the orbits at each working segment, will be multiplied by $kP{\displaystyle \prod_{i=1}^k{p_i}}$, but they will remain periodic, and with a period which is uniformly bounded by some integer $N$, which imply that the CA $F_M$ is it self periodic.

Given a CA configuration, let us consider each head together with the set of cells it visits during its periodic orbit, including also its left corresponding boundary counter, if the head interact with it at some moment.
Let $N_u$ be the period of this area. 
We choose the lexicographically minimal configuration of this area, say $u$.
The involution is defined by pairing up configurations symmetrically appearing in time with respect to $u$, in this portion of the tape: if the working tape contents evolve periodically as $u = w_0, w_1, w_2, \ldots, w_{N_u-1}$, then the involution is $w_i \leftrightarrow w_{N-1-i}$.

Boundary counters that do not interact with a head similarly have their counter state inverted.
Cells which are not visited by any head and that are not boundary counters, are not affected by the involution.
The process is repeated for every head in the configuration, defining in this way an involution for the whole cellular space.
Such involution can be computed with a CA of radius $N$, proving that $F_M$ is time symmetric.
\end{proof}

When the Turing machine $M$ is not periodic, it will have at least one non bounded orbit. Moreover, it will have at least one configuration that, starting from a given cell $i$, will visit an unbounded set of cells (either to the left or to the right), but it will not visit $i$ anymore~\cite{Kurk97}.
Thanks to the time arrow bit $b$, the CA will have both configurations with a head that visit only the left part of the tape, and configurations that visits only the right part of the tape.

Nevertheless, it is not possible to assert that there will be some trajectory where every cell is visited a finite number of times; indeed, for the machines in~\cite{KariOllinger}, the set of cells which are visited infinitely many times is always non-empty.

In any case, there will be some configuration such that the closure of its forward orbit contains a headless configuration.

\begin{lem}\label{lem:pjpi}
If $M$ is not periodic, 
then $F_M$ has the property $p_j \rightsquigarrow p_{i}$ if and only if  $i=j$ or $i=j\oplus_k 1$.
\end{lem}

\begin{proof}
It is easy to construct configurations of period $p_j$ for each $j$.
Thanks to the clock on the head of the machine, any configuration of period $p_j$ must have no head, and it also must have at least one cell with a boundary counter.

It is also easy to show that $F_M$ has the property $p_j \rightsquigarrow p_{j+1}$: since the machine (or its inverse) can walk arbitrarily far to the left, we can find a configuration where the head arrives to the cell $1$ at time $0$, coming from infinity.
We put a boundary counter with active clock $j$ at the origin.
The machine will see it, and the active counter will become $j+1$ (modulo $k$), the machine will flip its time direction and will move back to infinity without changing the counter anymore.

Such a configuration will have a headless configuration in the closure of its forward orbit (maybe several ones), and the period of these configurations will be $p_{j+1}$, because the counter is visited only once.
In the same way, when looking at the backward orbit, it will contain some headless configurations, all of them with period $p_j$.

Now let us suppose that $z$ is a configuration proving that $p_j \rightsquigarrow p_{j'}$, with $j\not=j'$.
We have that at least one head must be present in $z$, as otherwise the period will never change (as no boundary counter changes the active counter in the absence of heads).

If one of these heads is trapped inside a finite working segment, or otherwise has bounded movement, then $z$ cannot satisfy $p_j\rightsquigarrow p_{j'}$, because in the presence of a head, the orbit period is a multiple of $P$, and $P>p_jp_{j'}$.
Moreover, every configuration in the closure of the orbit of $z$ will have this head.
Thus $z$ can have at most two heads, each in (at least) a semi-infinite tape.

We can also assert that any counter in $z$ can be visited at most once, since otherwise the time arrow of the concerning machine would be flipped more than once, producing a periodic Turing orbit.
As discussed above, this would imply a period which is a multiple of $P$ on every point in the closure of the $z$ orbit.

Let $x\in \overline{\{F^n
(z)\}_{n\le 0}}$ and $y\in \overline{\{F^n(z)\}_{n\ge 0}}$ be two configurations, with $x$ of period $p_j$ and $y$ of period $p_{j'}$.
Configurations $x$, $y$ and $z$ have the same set of boundary counter cells, and all of those counters have period $p_j$ in $x$ and period $p_{j'}$ in $y$.
But only the head that is on the right half of the tape of $z$ can interact with a counter. Therefore, $x$ and $y$ have no head, and they have exactly one boundary counter, and this counter is the only boundary of the rightmost working segment of $z$.
This boundary can be visited only once, during the whole orbit of $z$; thus, its period can flip only once.
From this we conclude that if $p_j\not=p_{j'}$, then $j' = j+1$.
\end{proof}

\section{Proof of main result}
\label{sec:Proof}

We recall and prove the statement from the introduction, together with some additional properties.

\begin{mthm}
\label{thm:Intro}
The following problems are jointly undecidable: (Time-Symmetry), (Abstract-Time-Symmetry), (Weak-Time-Symmetry), (Weak-Abstract-Time-Symmetry), and (Periodicity). In particular, all four variants of time-symmetry are algorithmically undecidable.
\end{mthm}

\begin{proof}
Since the periodicity of reversible Turing machines is undecidable \cite{KariOllinger}.
We perform a many-one reduction from this problem.
Let $M$ be a reversible Turing machine.
In Section~\ref{sec:counters}, we constructed a reversible cellular automaton $F_M$ based on $M$.
We choose $k=3$, $p_0 = 2$, $p_1 = 3$, $p_2 = 5$, and $P=30$.

Let $P_1, P_2, P_3, P_4$ be the four time-symmetry variants from the theorem statement, listed in the same order. 
Recall that ``weakly'' means that the conjugating homeomorphism need not necessarily be an involution, and ``abstractly'' means that the conjugating homeomorphism need not necessarily commute with the shift.
Thus, $P_1 \subset P_2 \cap P_3$ and $P_2 \cup P_3 \subset P_4$.

If $M$ is periodic, then the cellular automaton $F_M$ is periodic and time-symmetric by Lemma~\ref{lem:PeriodicTS}.
Time-symmetry is the property $P_1$, and implies all the four properties, thanks to the stated the inclusions.

If $M$ is not periodic, then, by Lemma~\ref{lem:pjpi}, $F_M$ has the property $p_j \rightsquigarrow p_{i}$ if and only if $i=j$ or $i=j\oplus_k 1$.
Thus $F_M$ has property $p_1 \rightsquigarrow p_2$, but not $p_2 \rightsquigarrow p_1$.
Therfore, by Lemma~\ref{lem:NotTimeSymmetric}, it is not even weakly abstactly time-symmetric, i.e.\ it is not in $P_4$.
By the stated inclusions, it does not have any of the four properties.

We have proved that $F_M$ is either in the intersection of the five problems, or it is outside each of them.
Since (Periodicity) is undecidable, we conclude that the five problems are jointly undecidable, and that all four variants of time-symmetry are algorithmically undecidable.
\end{proof}

\section{Final comments}\label{sec:endings}

We introduced 4 new grades of time-symmetry and the first question to explore is whether these four notions are really different.
In~\cite{GKM12}, we can find two examples of abstractly time-symmetric CA which are not time-symmetric.
But the question about weak time-symmetry has not been studied before and, even if it seems clear that it defines a different class of CA, examples are evasive.

A first remark about this question is that, if we manipulate a little bit the equations, we obtain that if $F$ is conjugated with $F^{-1}$ through the automorphism $H$, then $F$ commutes with $H^2$ and $(F\circ H)^2=H^2$, which are very particular properties that may help to better understand weak-time-symmetry.

\begin{itemize}
\item {\bf Open question 1:} Is there a non-time-symmetric CA $F$ which is conjugated to $F^{-1}$ through a CA $H$?
\end{itemize}

Since periodicity is on our list of jointly undecidable problems, of course it says nothing of interest about time-symmetry of periodic cellular automata.

\begin{itemize}
\item {\bf Open question 2:} Is time-symmetry decidable for periodic cellular automata?
\end{itemize}

For periodic cellular automata, conjugacy of the induced $\Z$-dynamics is decidable~\cite{Ep17}, suggesting that abstract time-symmetry and abstract weak time-symmetry are also decidable within this class, but we have not proved this.
Up to our knowledge it is also not known whether conjugacy by a cellular automaton is decidable for periodic cellular automata (the undecidability of conjugacy in \cite{Salo22} is also a joint undecidability result including periodicity).

We note that the present proof immediately applies to cellular automata in dimensions greater than or equal to 1 (where of course the result was already known), but additionally it immediately works for cellular automata on a group $G$, provided that $\Z$ embeds in the group.
This is because we can consider the subgroup of reversible cellular automata that acts independently on configurations seen on cosets of $\Z$.
If our machine is conjugated to its inverse, its cosetwise application is as well.
Conversely, when it is not conjugated to its inverse, it is easy to extend the argument of Lemma~\ref{lem:pjpi}. More generally, it should be straightforward to use marker techniques from \cite{BaNiPa25} to generalize the result to automorphism groups of subshifts of finite type with sufficient mixing properties, on arbitrary finitely-generated infinite groups. One should also be able to prove undecidability of time-symmetry in a finitely-generated group of cellular automata, following the approach of \cite{Salo22}.

An interesting question is whether time-symmetry is decidable for Turing machines. There is no standard definition here, and one could consider conjugacy to the inverse in any containing group, such as the group of Turing machines defined in \cite{BarbieriKariSalo}. It seems likely that methods of \cite{Salo2026} could be used to attack or resolve some variants of this problem.

\begin{itemize}
\item {\bf Open question 3:} Which variants of time-symmetry are decidable for Turing machines?
\end{itemize}





While conjugacy is an elementary notion from dynamical systems, within cellular automata theory, a more computation-inspired notion has been introduced by Delorme {\it et al}~\cite{BulkII}: \emph{simulation}.
There, the question about which are the reversible CA that can \emph{simulate} its inverse is proposed (see Question 1 in~\cite{BulkII}).
In~\cite{NesmThey} several examples of reversible CA that cannot simulate its inverse are given. 
This notion of simulation admits space and time-scale adaptations, which imply that periodic CA are all simulated by the identity, and the identity simulates all of them.

This already separates this notion from time-symmetry, because in~\cite{GKM12} a non-time-symmetric periodic CA is exhibited.
Moreover, it is not difficult to see that, within the family of CA that we constructed here, each of them can simulate its own inverse, if the time-scale is chosen as a multiple of the period of every counter in the model.
The present research does not provide any progress on the relation between time-symmetry and the ability of simulating its own inverse. It only suggests that, even the weaker level of time-symmetry, weak abstract time-symmetry, seems much stronger than the ability to simulate its own inverse.

\begin{itemize}
\item {\bf Open question 4:} Is there a time-symmetric CA $F$ which cannot simulate $F^{-1}$?
\end{itemize}

\section*{Acknowledgements}

The second author acknowledges funding from Academy of Finland project 377501.

\section*{AI statement}

AI tools were not used in any way in this project.

\bibliographystyle{plain}
\bibliography{xbib}

\end{document}